\documentclass[11pt,reqno]{amsart}
\usepackage[T1]{fontenc}
\usepackage{lmodern,amssymb,mathtools,microtype}
\microtypesetup{expansion=false}
\usepackage[letterpaper,textwidth=6.04in,textheight=8.82in,centering,headsep=14pt]{geometry}
\usepackage{xcolor}
\definecolor{link}{RGB}{20,61,102}
\usepackage[colorlinks=true,linkcolor=link,citecolor=link,urlcolor=link,
  pdfauthor={Chenxiang Pan and Hongfu Guo},pdftitle={Degree-free block factorization of entropy from spectral independence}]{hyperref}
\allowdisplaybreaks[1]
\numberwithin{equation}{section}
\newtheorem{theorem}{Theorem}[section]
\newtheorem{proposition}[theorem]{Proposition}
\newtheorem{lemma}[theorem]{Lemma}
\newtheorem{corollary}[theorem]{Corollary}
\DeclareMathOperator{\TV}{TV}
\newcommand{\E}{\mathbb E}
\newcommand{\Prb}{\mathbb P}
\newcommand{\ind}{\mathbf 1}
\newcommand{\Hrel}{\mathrm D}
\newcommand{\cdv}{\mathcal D}
\newcommand{\given}{\,\Vert\,}
\newcommand{\doi}[1]{\href{https://doi.org/#1}{\nolinkurl{doi:#1}}}
\newcommand{\arxiv}[1]{\href{https://arxiv.org/abs/#1}{\nolinkurl{arXiv:#1}}}
\DeclareMathOperator{\Ent}{Ent}
\DeclareMathOperator{\Cov}{Cov}
\DeclareMathOperator{\Var}{Var}
\DeclareMathOperator{\osc}{osc}
\DeclareMathOperator{\supp}{supp}
\DeclareMathOperator{\BF}{BF}

\begin{document}
\title[Degree-free block factorization of entropy]{Degree-free block factorization of entropy\\
from spectral independence}
\author{Hongfu Guo}
\author{Chenxiang Pan}
\address{University of Science and Technology of China, Hefei, China}
\email[Hongfu Guo]{\href{mailto:guohongfu@mail.ustc.edu.cn}{guohongfu@mail.ustc.edu.cn}}
\email[Chenxiang Pan]{\href{mailto:cxpan@mail.ustc.edu.cn}{cxpan@mail.ustc.edu.cn}}
\date{}

\begin{abstract}
We prove a block factorization inequality for finite pairwise Gibbs
measures with arbitrary nonnegative block weights. Suppose that under
every feasible pinning the support is connected by single-site moves,
the positive one-site marginals are at least $b$, and the signed
influence matrix has largest eigenvalue at most $\eta$. The constant
depends only on $b$ and $\eta$. This removes the maximum degree from
the pairwise version of a problem of Caputo. We separate a bounded-degree
graph containing all hard constraints from positive interactions of
bounded total logarithmic oscillation at each vertex. Two observations
of a random edge sample reduce the proof to an estimate for small
connected components. We obtain entropy contraction for Swendsen--Wang
dynamics and give a full-support counterexample for general many-body
interactions. A separate argument gives the sharp uniform constant
$(1-L/2)^{-1}$ for positive pairwise systems with row sums of
log-potential oscillations at most $L<2$.
\end{abstract}
\maketitle

\section{Introduction}\label{sec:intro}

Consider a Gibbs sampler that chooses a random set of sites and resamples
their spins conditionally on the complement. How much relative entropy
does a single update remove? For independent spins, the least probability
with which a site is updated is a lower bound on the fraction removed.
For interacting spins, a natural question is whether a bound on conditional
pairwise influences suffices to recover this estimate up to a constant.

Caputo and Parisi \cite{CP} introduced weighted block factorization to
study this form of entropy decay. Anari, Liu and Oveis Gharan \cite{ALO} introduced
spectral independence as a way to control influences under pinnings.
Chen, Liu and Vigoda \cite{CLV} used it to obtain entropy factorization
for uniformly chosen blocks and, on bounded-degree graphs, for singleton
updates. Blanca et al.\ \cite[Theorem~1.7]{BCC} proved the corresponding
inequality for arbitrary block weights, with a constant depending on
the maximum degree. Caputo \cite[Problem~8.1]{Cap} asked whether the degree
dependence could be removed, pointing to the subcritical Curie--Weiss
model as a test case.

We answer this question for the pairwise systems of
\cite[Section~2.1]{BCC}, retaining the uniform bound on positive marginals
and the connectivity assumption used there. We also show why the class of
interactions matters. For general measures on a finite product space, the magnetization can
have a bottleneck near zero even when all configurations have positive
mass and the bounds on marginals and influences are uniform.

\subsection{Setting and results}
Let $G=(V,E)$ be a finite simple graph with $n=|V|\ge1$ and let
$X=(X_i)_{i\in V}$ take values in $\prod_{i\in V}Q_i$, where all $Q_i$
are finite. A pairwise system has law
\begin{equation}\label{eq:pairwise}
 \mu(x)=\frac{1}{\mathcal Z}\prod_{i\in V}u_i(x_i)
             \prod_{ij\in E}w_{ij}(x_i,x_j)
\end{equation}
with nonnegative factors and $\mathcal Z>0$. We use
$w_{ji}(c,a)=w_{ij}(a,c)$ when reversing an edge. Zero entries are
allowed. We discard values of zero marginal probability from each $Q_i$.

A \emph{pinning} fixes $X_U=\tau$ for some $U\subseteq V$ with
$\mu(X_U=\tau)>0$. The resulting law on the remaining sites is denoted
by $\mu^\tau$. We include the empty pinning. Statements involving the influence matrix
or the minimum coverage require at least one free site. With no free
sites all entropies vanish.
A law is \emph{totally connected} if the support of every $\mu^\tau$
is connected by moves changing one spin at a time. For $b>0$ it is
\emph{$b$-marginally bounded} if every positive one-site marginal
probability of every $\mu^\tau$ is at least $b$.

For a law $\lambda$ on the remaining sites, index the influence matrix
$J_\lambda$ by the pairs $(i,a)$ with $\lambda_i(a)>0$. Its diagonal
blocks vanish and, for $i\ne j$,
\begin{equation}\label{eq:influence}
 J_\lambda(i,a;j,c)
   =\lambda(X_j=c\mid X_i=a)-\lambda_j(c).
\end{equation}
We retain all signs. The matrix is self-adjoint for the inner product with weights
$\lambda_i(a)$. We say that $\mu$ is \emph{$\eta$-spectrally independent}
if $\lambda_{\max}(J_{\mu^\tau})\le\eta$ for every pinning with at least
one free site. We use the convention of \cite{BCC,Cap}, in which product
measures have parameter zero.

Write $\mu f$ for expectation and set
$\Ent_\mu f=\mu(f\log f)-(\mu f)\log(\mu f)$ for $f\ge0$, with
$0\log 0=0$. For $A\subseteq V$, let $\Ent_A f$ be the entropy in the
conditional law given $X_{A^c}$, where $A^c=V\setminus A$. For an array
of nonnegative block weights $\alpha=(\alpha_A)_{A\subseteq V}$ put
\[
 \gamma(\alpha)=\min_{i\in V}\sum_{A\ni i}\alpha_A .
\]
We write $\BF(C)$ if for all such $\alpha$ and all $f\ge0$,
\begin{equation}\label{eq:bf}
 \gamma(\alpha)\Ent_\mu f
       \le C\sum_{A\subseteq V}\alpha_A\,\mu[\Ent_A f].
\end{equation}
Taking $\alpha_{\{i\}}=1$ for all $i$ and all other weights zero
gives approximate tensorization. The same $C$ in \eqref{eq:bf} must
work for every family of overlapping blocks. On a pinned space, the
blocks and the minimum in $\gamma$ refer to the remaining sites.

\begin{theorem}[Degree-independent block factorization]\label{thm:main}
Fix $0<b\le1/2$ and $\eta\ge0$. Let $\mu$ be a totally connected,
$b$-marginally bounded, $\eta$-spectrally independent pairwise system
of the form \eqref{eq:pairwise}. Then every feasible pinning satisfies
$\BF(C)$ with a common finite constant $C=C(b,\eta)$, independent
of the number of sites, the maximum degree and the block weights.

More explicitly, put $q_i=|Q_i|$, $K=1+\eta/b$ and
\begin{equation}\label{eq:bp}
 B_+=\max_{i:q_i\ge2}
       2(q_i-1)\log\frac{1-(q_i-1)b}{b},
\end{equation}
where an empty maximum is taken to be zero.
If $\mu$ has full support on the active alphabets, one may take
\begin{equation}\label{eq:fullconstant}
 C=\big(1-\sqrt{1-e^{-B_+}}\big)^{-K}\le(2e^{B_+})^K.
\end{equation}
A choice for systems with hard constraints is given
in \eqref{eq:mainconstant}.
\end{theorem}

Since $q_i\le\lfloor 1/b\rfloor$, \eqref{eq:bp} is bounded in terms of
$b$ alone. For $b>1/2$ every site is deterministic. We interpret the
question in \cite[Theorem~6.3 and Problem~8.1]{Cap} as removing
the degree dependence in the class of \cite[Section~2.1]{BCC}.
The terminology in \cite[Section~1.2]{Cap} also allows general
finite product-space laws. For that interpretation
Proposition~\ref{prop:counter} gives a negative answer even with
full support. Proposition~\ref{prop:two} explains the need for the
marginal and connectivity assumptions in the pairwise theorem.

\newpage
\begin{corollary}[Converse under pinnings]\label{cor:equivalence}
For a family of totally connected pairwise systems with a common
marginal lower bound, uniform spectral independence, uniform approximate
tensorization under all pinnings, and uniform block factorization
under all pinnings are equivalent. Approximate tensorization with
constant $C\ge1$ under every pinning gives spectral independence
with parameter $C-1$.
\end{corollary}
\begin{proof}
The forward implication follows from Theorem~\ref{thm:main}, and
$\BF(C)$ includes singleton weights. For the converse,
fix a pinning, write $\lambda$ for the conditional law and take
$g=\sum_i h_i(X_i)$ with $\lambda_i h_i=0$. Expanding \eqref{eq:bf}
at $f=1+\varepsilon g$ to second order with $\alpha_{\{i\}}=1$ and
all other weights zero gives
\[
 \Var_\lambda g\le C\sum_i\lambda[\Var_i g]
           \le C\sum_i\lambda_i(h_i^2).
\]
Here $\Var_i$ conditions on all sites other than $i$. The left side is
$\langle h,(I+J_\lambda)h\rangle$ in the weighted inner product.
Since $J_\lambda$ kills vectors constant on each site, taking $C\ge1$
gives $\lambda_{\max}(J_\lambda)\le C-1$. See also \cite{AJK} for
the spectral-gap formulation of this necessity argument.
\end{proof}

\subsection{Context and proof strategy}
Blanca and Zhang \cite{BZ} obtained bounds polynomial in the maximum
degree for global dynamics. Caputo, Chen and Parisi \cite{CCP} proved
degree-independent block estimates by stochastic localization under
conditions on the interaction matrix and for the graphical Ising model
in the tree-uniqueness regime. In particular, their
Corollaries~2.3 and~2.4 give $C\le(1-\beta)^{-1}$ for the Curie--Weiss
law proportional to
$\exp\{\beta(\sum_i x_i)^2/(2n)+\sum_i h_i x_i\}$, $x_i\in\{-1,1\}$,
throughout $0\le\beta<1$. Theorem~\ref{thm:main} requires no control of spectral
independence under changes of the external field beyond pinnings.

The estimate of Section~\ref{sec:weak} is independent of
Theorem~\ref{thm:main}. It uses strict positivity and a bound on mixed
differences of the log density. Its sharpness for a row-sum bound
comes from the same Curie--Weiss family.

\subsection{Organization of the main proof}
On a complete graph even a small fraction of the vertices induces a
single component. To use a small-component argument we first have
to decide which edges can be removed.
\begin{enumerate}
\item Section~\ref{sec:entropy} uses spectral independence under pinnings
to lower-bound the expected entropy in a Bernoulli set of sites.
\item Section~\ref{sec:structure} constructs a graph $H$ of bounded degree.
All edges off $H$ are positive and their log potentials have bounded
total oscillation at each vertex.
\item Section~\ref{sec:edge} samples candidate edges off $H$ and accepts
a subset according to the spins. Observing the accepted edges and their
endpoint spins leaves a law on $H$. Revealing also the candidates
and their endpoint spins gives an ordinary pinning. Comparing the two
observations avoids imposing spectral independence on the first
posterior.
\item Section~\ref{sec:components} samples the sites independently of
the edge experiment. We order the components of the induced subgraph
of $H$ by size and apply the chain rule within each color class to
handle all block weights at once.
\end{enumerate}
For full support, only Section~\ref{sec:entropy}, the elementary
bound of Section~\ref{sec:fullbudget} and the edge comparison are
needed. Section~\ref{sec:chains} applies the results to heat-bath
and cluster dynamics.

\section{Relative entropy under random pinnings}\label{sec:entropy}

We use natural logarithms. For $\nu\ll\mu$ let
$D=\Hrel(\nu\given\mu)=\sum_{x:\nu(x)>0}\nu(x)\log(\nu(x)/\mu(x))$. Write
$D_U=\Hrel(\nu_U\given\mu_U)$ for the marginal divergence on $U$,
abbreviating $D_{\{i\}}$ and $D_{\{i,j\}}$ to $D_i$ and $D_{ij}$.
For disjoint $U,W$ define
\begin{align}
 \cdv(U\mid W)&=D_{U\cup W}-D_W \notag\\
 &=\E_\nu\Hrel\big(\nu(X_U\mid X_W)\given\mu(X_U\mid X_W)\big),
 \label{eq:conditional}\\
 F(A)&=\cdv(A\mid A^c)=D-D_{A^c}.\label{eq:F}
\end{align}
The relative entropy chain rule \cite[Section~2.5]{CT} gives \eqref{eq:conditional}, and $F$ is increasing under
inclusion. By homogeneity we may take $\mu f=1$, omitting the trivial
zero case. With $\nu=f\mu$ we have $D=\Ent_\mu f$ and
$F(A)=\mu[\Ent_A f]$.

\begin{lemma}[Conditioning and observations]\label{lem:rules}
If $U,R,W$ are disjoint and $X_U$ and $X_R$ are conditionally independent
given $X_W$ under $\mu$, then
\begin{equation}\label{eq:increase}
 \cdv(U\mid W)\le\cdv(U\mid W\cup R).
\end{equation}
Let $Y$ be any finite observation generated from $X$ by the same
probability kernel under both laws. Use subscripts $Y$ for the observation
laws and $y$ for the posterior laws given $Y=y$. For the posterior pair
define $F_y$ by \eqref{eq:F}. Then
\begin{align}
 \E_{\nu_Y}\Hrel(\nu_y\given\mu_y)
 &=D-\Hrel(\nu_Y\given\mu_Y),\label{eq:observation}\\
 \E_{\nu_Y}F_y(A)&\le F(A)\qquad(A\subseteq V).\label{eq:posterior}
\end{align}
\end{lemma}
\begin{proof}
In \eqref{eq:increase} the reference conditional law is unchanged
by the extra observation. The test law before this observation
is a mixture of the conditional test laws afterwards. Convexity
of relative entropy in its first argument proves the inequality,
as in \cite[Lemma~2.7]{BCC}.
For \eqref{eq:observation}, expand the joint divergence of $(X,Y)$
in both orders. Conditioning on $X$ leaves zero divergence between
the two kernels. In particular an observation cannot increase
divergence. Apply this fact to the projection of $(Y,X_{A^c})$
onto $X_{A^c}$. By the chain rule the left side of
\eqref{eq:posterior} is $D$ minus the joint divergence on
$(Y,X_{A^c})$, hence is at most $D-D_{A^c}$.
\end{proof}

For another form of the posterior comparison see
\cite[Lemma~3.5]{CCP}. All posterior averages here use $\nu_Y$.
In particular any refinement
of an observation decreases the average divergence left in $X$.
No independence of the spins under $\nu$ is assumed.

\subsection{Marginal divergence and Bernoulli sampling}
Let $S_r$ denote a random subset of the sites, independent of the spins,
in which every site is retained independently with probability $r$.
We adapt the two-coordinate estimate of
\cite[Lemma~5.4]{BCC} and \cite[Lemma~6.8]{Cap}. A direct induction
gives a real exponent without rounding. We include the proof since the
same exponent enters both the block and the cluster estimates.

\begin{lemma}[Entropy retained on a Bernoulli set]\label{lem:bernoulli}
Suppose that $\mu$ is $b$-marginally bounded and
$\eta$-spectrally independent. Put $K=1+\eta/b$. For any $\nu\ll\mu$,
\begin{equation}\label{eq:bernoulli}
 \sum_i D_i\le KD,\qquad \E F(S_r)\ge r^K D\quad(0\le r\le1).
\end{equation}
Both estimates hold after any feasible pinning.
\end{lemma}

\begin{proof}
We prove the first assertion by induction on the number $m$ of free
sites, writing $\mu$ for the current conditional law. The case $m=1$
is immediate. Set $g_i=\nu_i/\mu_i$ on the support of $\mu_i$.
For a finite test function $u$, nonnegativity of the divergence
from $\nu_{ij}$ to the probability proportional to $e^u\mu_{ij}$ gives
$D_{ij}\ge \nu_{ij}u-\log\mu_{ij}e^u$. Test with $\log(g_i g_j)$
and use $\log t\le t-1$ to get
\[
 D_{ij}\ge D_i+D_j-\log\mu(g_i g_j)
          \ge D_i+D_j-\Cov_\mu(g_i,g_j).
\]
For vanishing densities one can first replace each $g_i$ in the test
function by $g_i+\varepsilon$ and then pass to the limit.
By \eqref{eq:influence}, applied to the vector $g_i(a)-1$,
\[
 \sum_{i\ne j}\Cov_\mu(g_i,g_j)
 \le \eta\sum_i\Var_\mu(g_i)
 \le \frac{\eta}{b}\sum_i D_i.
\]
For the last estimate we use the comparison in
\cite[eq.~(68)]{MZ}. The positive and negative parts of $v=\nu_i-\mu_i$
have mass $\|v\|_1/2$ each. Pinsker's inequality with natural
logarithms gives
\[
 \Var_\mu(g_i)=\sum_{a:\mu_i(a)>0}\frac{v(a)^2}{\mu_i(a)}
 \le\frac{\|v\|_2^2}{b}
 \le\frac{\|v\|_1^2}{2b}\le\frac{D_i}{b}.
\]
For completeness, project the two laws onto the event $\{v\ge0\}$.
For nonidentical laws the reference probability lies in $(0,1)$.
Binary relative entropy has second derivative $1/[x(1-x)]\ge4$
in the first probability, so it is at least twice the squared
probability difference. Continuity handles endpoints, and projection
can only decrease divergence.

Apply the induction hypothesis after fixing
$X_i$, then average over $\nu_i$. This gives
$\sum_{j\ne i}(D_{ij}-D_i)\le K(D-D_i)$. Thus, with $U=\sum_iD_i$,
summing over ordered pairs gives
\[
 \big(2(m-1)-\eta/b\big)U
 \le\sum_{i\ne j}D_{ij}
 \le(m-1)U+K(mD-U).
\]
Our choice of $K$ reduces this to $mU\le KmD$.

For any fixed $A$, the difference $F(A)-F(A\setminus\{i\})$ for
$i\in A$ equals $\cdv(\{i\}\mid A^c)$. Applying the first assertion
conditionally on $X_{A^c}$ bounds the sum of these differences by
$KF(A)$. Differentiating $h(r)=\E F(S_r)$ one coordinate at a time,
we obtain
\[
 rh'(r)=\E\sum_{i\in S_r}
       \big(F(S_r)-F(S_r\setminus\{i\})\big)\le Kh(r).
\]
Consequently $r^{-K}h(r)$ is nonincreasing on $(0,1]$. Since
$h(1)=D$, the second assertion follows.
\end{proof}

In particular, if $\eta=0$ the law is a product. Apply
$\sum_iD_i\le D$ to a point mass at any feasible $x$ to get
$\mu(x)\le\prod_i\mu_i(x_i)$. Since both sides sum to one over the
whole product, equality holds everywhere.

\subsection{Two ways to use conditional independence}
\begin{lemma}[Conditional product inequalities]\label{lem:product}
Suppose the spins in $I$ are independent given $X_{I^c}$ under $\mu$.
Then
\begin{equation}\label{eq:shearer}
 \gamma(\alpha)F(I)\le\sum_A\alpha_A F(A\cap I)
                     \le\sum_A\alpha_A F(A).
\end{equation}
If $U\subseteq I$ is fixed and $J$ is a random subset of $U$ with
$\Prb(i\in J)\le t$ for every $i\in U$, then
\begin{equation}\label{eq:thin}
 \E_J\cdv(J\mid U^c)\le t F(U).
\end{equation}
Here the pair of laws in $\cdv$ is held fixed as $J$ varies.
\end{lemma}
\begin{proof}
Order $I$ and let $P_i$ be the predecessors of $i$. The chain rule
expands $F(I)$ into terms $\cdv(\{i\}\mid I^c\cup P_i)$.
In $F(A\cap I)$ each surviving term conditions on at least
these sites, since the omitted sites are in the exterior.
By \eqref{eq:increase} the term can only increase. Summing the weights
gives \eqref{eq:shearer} by monotonicity of $F$.

For \eqref{eq:thin} order $U$ once and for all. Its spins are
independent given $X_{U^c}$. In the chain expansion of
$\cdv(J\mid U^c)$ the retained terms condition on \emph{fewer}
predecessors than in $F(U)$, since the exterior is still $U^c$.
Each is bounded above by its term in $F(U)$ by \eqref{eq:increase}.
Average and use the inclusion probability bound.
\end{proof}

The first inequality is the conditional product case of the weighted
Shearer inequality \cite[Lemmas~4.1 and 6.9]{Cap}. The second is its
marginal form. Its fixed order will allow random component sizes
outside $I$ in Section~\ref{sec:components}.

\section{Separating the hard constraints}\label{sec:structure}
Our aim is to find a spanning subgraph $H$ for which $\Delta(H)\le d$
and to redistribute one-site factors so that
\begin{equation}\label{eq:budget}
 1\le w_e\le e^{M_e}\quad(e\in E'=E\setminus E(H)),\qquad
 \max_{i\in V}\sum_{\substack{e\in E'\\ e\ni i}}M_e\le B .
\end{equation}
Both $d$ and $B$ must depend only on $b,\eta$. The factors on $H$
are unrestricted. Throughout this section the alphabets contain
only globally feasible values. In particular all one-site factors
are positive.

\subsection{Normalizing positive edges and the full-support case}
\label{sec:fullbudget}
For each site choose $o_i\in Q_i$. On every strictly positive
edge write $\ell_{ij}=\log w_{ij}$ and set
\begin{equation}\label{eq:anchor}
 \psi_{ij}(a,c)=\ell_{ij}(a,c)-\ell_{ij}(o_i,c)
                -\ell_{ij}(a,o_j)+\ell_{ij}(o_i,o_j),
 \qquad M_{ij}=\osc\psi_{ij}.
\end{equation}
Here $\osc h=\max h-\min h$ on the indicated finite domain.
The log potential $\psi_{ij}-\min\psi_{ij}$ differs from the original
by a sum of one-site functions and a constant, which can be absorbed
into the site factors and normalizer. The number $M_{ij}=M_{ji}$ is
symmetric. We use zero log potentials for absent edges.

\begin{lemma}[Full-support row bound]\label{lem:full}
If the pairwise law has full support and is $b$-marginally bounded,
\eqref{eq:budget} holds with $H$ edgeless and $B=B_+$ from \eqref{eq:bp}.
\end{lemma}
\begin{proof}
All active edge tables are strictly positive. Fix $i$ with $q_i\ge2$.
For $a\ne o_i$ the conditional log odds of $a$ against $o_i$ at $i$
are a constant plus $\sum_{j\ne i}\psi_{ij}(a,X_j)$. Each of the
two probabilities lies in $[b,1-(q_i-1)b]$. Every combination of
neighbor values is feasible, so extrema of the summands can be
attained simultaneously. Thus
\[
 \sum_{j\ne i}\osc_c\psi_{ij}(a,c)
 \le 2\log\frac{1-(q_i-1)b}{b}.
\]
All row ranges contain zero since $\psi_{ij}(a,o_j)=0$, and the
reference row vanishes. The length of the smallest interval containing
all row ranges is at most the sum of their lengths. Hence
$M_{ij}\le\sum_{a\ne o_i}\osc_c\psi_{ij}(a,c)$.
Sum over $j$. For a deterministic site all incident normalized
log tables vanish.
\end{proof}

\subsection{Counting incompatible pairs}
A zero on an edge of the given representation forbids a pair of
values. Other pairs may be impossible because of constraints elsewhere.
We count all incompatible pairs of sites using the current law.

\begin{lemma}[Incompatible neighbors and a single pin]\label{lem:forbid}
Fix $0<b\le 1/2$. Let $\lambda$ be any finite coordinate law with positive one-site
probabilities bounded below by $b$ and
$\lambda_{\max}(J_\lambda)\le\eta$. Join distinct sites $i,j$ if
some individually possible values at the two sites have zero joint
probability. Set $s=\eta(1-b)^2/b^2$. A site with $q_i$ possible
values has at most $\lfloor(q_i-1)s\rfloor$ neighbors.
Fixing one specified possible value at $i$ can shrink the alphabets
of at most $\lfloor s\rfloor$ other sites.
\end{lemma}
\begin{proof}
Let $p_i$ be the marginal vector at $i$, let $W$ be diagonal with
entries $p_i(a)$ on the active pairs, and put
$M=W^{1/2}J_\lambda W^{-1/2}$. Its diagonal blocks vanish, and
\[
 M_{ia,jc}=
 \frac{\lambda(X_i=a,X_j=c)-p_i(a)p_j(c)}
      {\sqrt{p_i(a)p_j(c)}}\qquad (i\ne j).
\]
For $v_i=(\sqrt{p_i(a)})_a$ set $P_i=I-v_iv_i^\top$ and
$P=\bigoplus_i P_i$. Then $M=PMP$, and $P+M$ is the covariance
matrix of the normalized indicators $\ind_{\{X_i=a\}}/\sqrt{p_i(a)}$.
On the range of $P$ the spectrum of $M$ lies in $[-1,\eta]$.
Applying $(t+1)(\eta-t)\ge0$ on this interval, and using that
$M$ vanishes on the kernel of $P$, gives
\[
 M^2\preceq(\eta-1)M+\eta P.
\]
Taking the trace on block $i$ and, separately, the entry $ia,ia$ yields
\begin{equation}\label{eq:traces}
 \sum_{j\ne i}\|M_{ij}\|_{\mathrm F}^2\le\eta(q_i-1),
 \qquad
 \sum_{j\ne i}\|M_{ia,j\cdot}\|_2^2\le\eta(1-p_i(a)).
\end{equation}
Here $M_{ij}$ denotes a matrix block only within this proof.

If $p=p_i(a)$ and $u=p_j(c)$ are positive but the pair is forbidden,
then $p,u<1$ and $|M_{ia,jc}|^2=pu$. Projecting the coordinate vectors
by $P_i,P_j$ and applying Cauchy--Schwarz gives
\[
 pu\le (1-p)(1-u)\|M_{ij}\|_{\mathrm F}^2,\qquad
 pu\le (1-u)\|M_{ia,j\cdot}\|_2^2 .
\]
Each neighbor contributes at least $b^2/(1-b)^2$ to the first
sum in \eqref{eq:traces}. Each site affected by the specified pin
contributes at least $pb/(1-b)$ to the second. These are the two
claims.
\end{proof}

Let $H_0$ be the graph of actual edge tables having a zero. It
determines the support together with the site alphabets. Under the
hypotheses of Theorem~\ref{thm:main}, Lemma~\ref{lem:forbid} applies
after each feasible pinning. In particular, along any feasible
sequence of $t$ pins at most $t\lfloor s\rfloor$ unpinned sites
lose a value. The argument allows losses to propagate beyond
the neighborhood in $H_0$.

\subsection{Oscillation on constrained supports}
The following lemma replaces the independent choice of neighbor
values in Lemma~\ref{lem:full}. It is a statement about the set of
feasible configurations and the probabilities of local patterns.

\begin{lemma}[Oscillation of an additive function]\label{lem:osc}
Suppose the support of $\lambda$ is specified by site restrictions
and pair constraints on a graph of maximum degree $d_0$.
Assume it is connected by single-site moves, that $\lambda$ is
$b$-marginally bounded under all feasible pinnings, and that each
site has at most $q\ge2$ possible values. For $G(x)=\sum_j g_j(x_j)$,
\begin{equation}\label{eq:osc}
 \sum_j\osc_{\supp\lambda_j}g_j
 \le (d_0+1)(q-1)b^{-d_0}\osc_{\supp\lambda}G .
\end{equation}
\end{lemma}
\begin{proof}
Color the constraint graph with at most $d_0+1$ colors by the greedy
algorithm. Given a feasible exterior $z$ of one color class $I$, the
feasible fiber is a product $\prod_{j\in I}A_j(z)$, even though the
conditional probabilities may be dependent. With
$Z_j(z)=\osc_{A_j(z)}g_j$, independent choices in this fiber give
\[
 \sum_{j\in I}Z_j(z)\le\osc_{\supp\lambda}G.
\]
For each $j$ join two distinct feasible values at $j$ if a common
exterior allows both. This graph of values is connected, by projecting
paths in the support onto $j$. Take a simple path from a minimizing
to a maximizing value of $g_j$. Unless the oscillation is zero, some
edge of the path has difference at least
$\osc_{\supp\lambda_j}g_j/(q-1)$.

Fix one exterior witnessing that edge and retain only its values on
the constraint neighbors of $j$. This pattern has probability at
least $b^{d_0}$ by successive pinning. It is determined by $z$,
and whenever it occurs both values at $j$ are allowed. Therefore
$\E Z_j\ge b^{d_0}\osc_{\supp\lambda_j}g_j/(q-1)$. These bounds
hold separately for each $j$ and do not require simultaneous witnesses.
Average the fiber estimate and sum over the color classes.
\end{proof}

\subsection{A fixed decomposition}
Set $q=\max\{2,\max_i q_i\}\le\lfloor1/b\rfloor$,
$\Lambda=\log((1-b)/b)$ and define
\begin{align}
 s&=\eta(1-b)^2/b^2,\quad h=\lfloor s\rfloor,\quad
 d_0=\min\{qh,\lfloor(q-1)s\rfloor\}, \notag\\
 m_0&=d_0[1+(q-1)h],\qquad
 B_0=2\Lambda(q-1)^2(d_0+1)b^{-d_0}. \label{eq:structconstants}
\end{align}
The two bounds for $d_0$ use, respectively, a union over the possible
values at one site and the block trace in Lemma~\ref{lem:forbid}.

\begin{proposition}[Bounded degree and bounded oscillation]\label{prop:structure}
Under the hypotheses of Theorem~\ref{thm:main}, there is a graph $H$
containing $H_0$ such that \eqref{eq:budget} holds after normalization,
with
\begin{equation}\label{eq:struct}
 \Delta(H)\le d=2m_0,\qquad B=2B_0 .
\end{equation}
One choice of graph and normalized potentials works for all further
pinnings, by deleting pinned vertices and restricting the alphabets.
\end{proposition}
\begin{proof}
We first obtain a row estimate with at most $m_0$ exceptional sites
in each row. Fix $i$ with at least two possible values. Form the
connected graph of values at $i$ as in Lemma~\ref{lem:osc}. Choose a
spanning tree rooted at $o_i$. Write $N_i$ for the neighbors of $i$
in $H_0$. For each tree edge $t=(a,a')$ oriented from parent to child,
choose a feasible pattern $\tau_t$ on $N_i$ allowing both values,
using a witnessing exterior. There are at most $d_0$ sites in $N_i$.

\smallskip
\noindent\emph{Exceptional sites.}
Let $E_i$ consist of $N_i$ together with the sites other than $i$
whose alphabets shrink under one or more of the separate pinnings
$\tau_t$. Each pinning affects at most $d_0h$ additional sites.
The same $N_i$ is used throughout, so $|E_i|\le m_0$.
The patterns for different edges are never imposed together.

\smallskip
\noindent\emph{Log odds on a pinned support.}
After $\tau_t$ both values at $i$ are allowed at every feasible
exterior of $i$. Their full conditional probabilities are between
$b$ and $1-b$. Their log odds, in the order $a'$ against $a$, have
the form
\[
 c_t+\sum_{j\notin N_i\cup\{i\}} g_{tj}(X_j),
 \qquad
 g_{tj}(c)=\ell_{ij}(a',c)-\ell_{ij}(a,c).
\]
Here $c_t$ is finite because each incident hard factor is positive
at both values in the chosen pattern. The free sites still have a
support specified by the induced hard graph and site restrictions.
Apply Lemma~\ref{lem:osc} to $\mu^{\tau_t}$ with the summand at $i$
equal to zero. The log odds have oscillation at most $2\Lambda$.
Dropping the exceptional sites leaves
\begin{equation}\label{eq:row}
 \sum_{j\notin E_i\cup\{i\}}\osc_{Q_j}g_{tj}
 \le 2\Lambda(d_0+1)(q-1)b^{-d_0},
\end{equation}
because all the indicated alphabets are unchanged.

\smallskip
\noindent\emph{From differences to whole tables.}
For $j\notin E_i\cup\{i\}$, telescoping along the rooted tree gives
\[
 \psi_{ij}(a,c)=\sum_{t\in[o_i,a]}
                  \big(g_{tj}(c)-g_{tj}(o_j)\big).
\]
Compare this entry with $\psi_{ij}(\bar a,\bar c)$. A tree edge
common to the two paths contributes $g_{tj}(c)-g_{tj}(\bar c)$.
An edge in just one path contributes a difference from the reference
value, up to sign. Thus \emph{each edge is charged at most once}.
By \eqref{eq:row},
\[
 M_{ij}\le\sum_t\osc_{Q_j}g_{tj},
 \qquad \sum_{j\notin E_i\cup\{i\}} M_{ij}\le B_0 .
\]
For a deterministic site, there is no hard neighbor on the active
alphabets, and all normalized tables vanish. We use $E_i=\varnothing$.

\smallskip
\noindent\emph{A symmetric threshold.}
For any $u>0$, keep in $H$ every hard edge and every positive edge
with $M_{ij}>u$. At $i$, at most $m_0$ edges go to $E_i$.
Of the other edges at most $\lfloor B_0/u\rfloor$ are kept.
The remaining row sum is at most $B_0+um_0$.
If $B_0m_0>0$ choose $u=B_0/m_0$. If $B_0=0$, keep all hard edges
and all edges of positive oscillation, which can only go to $E_i$
in each row. If $m_0=0$, take $H$ edgeless. These choices prove
\eqref{eq:struct}.

The threshold uses the symmetric $M_{ij}$, so no incoming bound on
the directed relation $j\in E_i$ is needed. After a pinning, factors
at pinned endpoints become one-site factors or constants. Restriction
can only decrease the oscillation of a fixed table, even if a reference
value has disappeared.
\end{proof}

\section{Comparing two edge observations}\label{sec:edge}
In this section any decomposition satisfying \eqref{eq:budget} may be
used. There is no smallness condition on $B$. We first isolate a
probabilistic fact about the endpoints of independent random edges.
A related comparison for unions of independent random sets with
additional site noise appears in \cite[Lemmas~2.1--2.2]{Spi}.
For pairs, the following argument also works without site noise.

\subsection{Deleting both endpoints of a candidate edge}
For a set of edges $P$, let $v(P)$ be the union of their endpoints.
Write $T\succeq S$ if every increasing function of a set has at
least as large an expectation on $T$ as on $S$.
\begin{lemma}[Independent endpoint deletions]\label{lem:delete}
Let $P$ contain each $e\in E'$ independently with probability
$1-e^{-M_e}$, and let $S_p$ be independent of $P$, $0\le p\le1$.
Under the row-sum bound in \eqref{eq:budget},
\begin{equation}\label{eq:r}
 S_p\setminus v(P)\succeq S_{r(p,B)},\qquad
 r(p,B)=1-\sqrt{1-p(2-p)e^{-B}} .
\end{equation}
This homogeneous comparison parameter is best possible given $p,B$.
\end{lemma}
\begin{proof}
Process one edge at a time. The update deletes its two endpoints
with probability $1-k$, where $k=e^{-M_e}$, and otherwise does nothing.
The update preserves stochastic order, since using the same deletion
decision for two nested sets preserves inclusion.

Suppose the current lower bound is a product law, with absence
probabilities $u,v$ at the two endpoints. After the update this law
dominates a product law with new absence probabilities
\[
 u'=\sqrt{1-k+ku^2},\qquad v'=\sqrt{1-k+kv^2},
\]
leaving the rest unchanged. To check this, condition on the other
sites and consider the four nonconstant increasing events on two
bits. For either individual presence use
$1-k+ku\le u'$ and $1-k+kv\le v'$. For at least one presence use
$1-k+kuv\le u'v'$ by Cauchy--Schwarz. For both presences use
\[
 (1-u')(1-v')\le k^2(1-u)(1-v)\le k(1-u)(1-v).
\]
The event inequalities suffice by taking level sets of an increasing
function. This proves the product comparison at each step.

At a vertex the quantity one minus the squared absence probability
starts at $p(2-p)$ and is multiplied by $e^{-M_e}$ for every incident
edge. It ends at a value at least $p(2-p)e^{-B}$. This yields the
claimed marginal lower bound in a product law. On a graph consisting
of one edge of weight $B$, the probability that at least one site
survives is $p(2-p)e^{-B}$, which equals $1-(1-r(p,B))^2$.
\end{proof}

\subsection{The two observations}
Candidate sampling and thinning are used in stochastic cutoff and
potential switching \cite{SM,Sas}. The accepted-edge observation is
also related to the event construction in \cite[Remark~1.5]{CJM}.
We use the candidate and accepted graphs at different stages of an
entropy comparison.

For $e=ij\in E'$ write $w_e(X)=w_{ij}(X_i,X_j)$. Independently of
$X$, put each edge in a candidate set $P$ with probability
$1-e^{-M_e}$, independently across edges. Given $X$ and $P$, accept
each candidate independently with probability
\begin{equation}\label{eq:accept}
 \frac{1-w_e(X)^{-1}}{1-e^{-M_e}} .
\end{equation}
An edge with $M_e=0$ is never proposed. By \eqref{eq:budget} these
probabilities belong to $[0,1]$. Write $R\subseteq P$ for the accepted
set and $v(R)$ for the union of its endpoints. Our observation is
\[
 Z=(R,X_{v(R)}).
\]
The candidate set remains hidden. Given $X$, the acceptance indicators
are independent with success probabilities $1-w_e(X)^{-1}$.

\begin{proposition}[Posterior law and retained divergence]\label{prop:obs}
Let $\mu$ be a pairwise system satisfying \eqref{eq:budget} and the
hypotheses of Lemma~\ref{lem:bernoulli}. For $z$ of positive $\mu_Z$-probability,
the conditional law $\mu_z$ is a pairwise system on $H$ with the observed
spins fixed. Its support is the original support restricted to the observed
endpoint values. If $\mu$ is totally connected, then so is $\mu_z$.
Given any feasible exterior of $s$ sites, every positive conditional
atom on those sites has probability at least
\begin{equation}\label{eq:atom}
 a^s,\qquad a=b e^{-B}.
\end{equation}
For every $\nu\ll\mu$ and $0<p\le1$, take $S_p$ independently of
$(X,P,R)$. Then
\begin{equation}\label{eq:lower}
 \E_{\nu_Z}\E_{S_p} F_z(S_p)\ge r(p,B)^K D,\qquad K=1+\eta/b.
\end{equation}
\end{proposition}

\begin{proof}
For a fixed observation, every unaccepted edge in $E'$ contributes
$w_e(X)w_e(X)^{-1}=1$ to the unnormalized posterior density. An accepted
edge contributes $w_e(X)-1$, a positive constant once its endpoints are
specified. Thus $\mu_z$ has the asserted graph and support. We keep
pinned sites as deterministic coordinates. For a set of $s$ sites and
a fixed exterior, the original law with the observed pins gives each
feasible atom probability at least $b^s$, by successive conditioning.
On this fiber the sum of the deleted log potentials has oscillation
at most $sB$, since only edges touching these sites can vary.
Normalization can therefore
decrease any probability by a factor of at most $e^{sB}$, proving
\eqref{eq:atom}.

To prove \eqref{eq:lower}, set $S=S_p$ and $T=S\setminus v(P)$.
The left side of \eqref{eq:lower} is the mean divergence left by
$(Z,S,X_{S^c})$. Refine this observation by revealing $P$ and
$X_{v(P)}$. The refined observation specifies $P,S,X_{T^c}$, together
with the acceptance decisions. Conditional on $P,S,X_{T^c}$, all
acceptance probabilities depend only on known spins. The decisions
therefore reveal no further information about $X_T$. Since $(P,S)$ is
independent of $X$ under both initial laws, \eqref{eq:observation} gives
\begin{equation}\label{eq:refine}
 \E_{\nu_Z}\E_S F_z(S)\ge \E_{P,S} F(T).
\end{equation}

Lemma~\ref{lem:delete}, monotonicity of $F$ and
Lemma~\ref{lem:bernoulli} give
\[
 \E_{P,S}F(T)\ge \E F(S_{r(p,B)})\ge r(p,B)^K D.
\]
This proves \eqref{eq:lower}.
\end{proof}

Two distinctions will be useful. First, the lower bound
\eqref{eq:atom} concerns an entire fiber with its complement fixed.
For a hard constraint, a positive marginal in a partially pinned
posterior need not be positive in every extension. Second, the
observation $Z$ is generated before the site set $S_p$ and does not
use it. Thus $S_p$ is still a product sample given $Z$ under either
initial law. We use spectral independence only for the original law
and its ordinary pinnings.

\begin{proof}[Proof of the full-support assertion of Theorem~\ref{thm:main}]
Use Lemma~\ref{lem:full} and Proposition~\ref{prop:obs} with $p=1$.
Each $\mu_z$ is a product, possibly with deterministic sites.
Apply \eqref{eq:shearer} with $I=V$ in each posterior. By
\eqref{eq:posterior},
\[
 \gamma(\alpha)r(1,B_+)^KD
 \le\gamma(\alpha)\E_{\nu_Z}F_z(V)
 \le\sum_A\alpha_A\E_{\nu_Z}F_z(A)
 \le\sum_A\alpha_A F(A).
\]
This gives \eqref{eq:fullconstant} since
$1-\sqrt{1-x}\ge x/2$ on $[0,1]$.
Under pinning one may restrict the same normalized tables, keeping
the original upper bound $B_+$.
\end{proof}

\section{From sparse random sets to arbitrary blocks}\label{sec:components}
We now work with a fixed reference law on $H$. It can be a posterior
from Proposition~\ref{prop:obs}. Its only probabilistic assumptions
will be connectivity and a lower bound on conditional atoms.
We adapt the component reduction of \cite[Section~4]{CLV} and
\cite[Section~3]{BCC}. We separate the cost of a single component
from the averaging over sizes.

\subsection{A local estimate for partitions}
\begin{lemma}[Finite connected support]\label{lem:finite}
Let $\lambda$ have $m\ge2$ support points, each of probability at
least $\delta>0$, connected by single-site moves. For every partition
$\mathcal P$ of the sites and $f\ge0$,
\[
 \Ent_\lambda f\le\frac{2(m-1)}{\delta}
             \sum_{J\in\mathcal P}\lambda[\Ent_J f].
\]
\end{lemma}
\begin{proof}
Put $g=\sqrt f$, take $u=\min g$ and $v=\max g$ on the support, and
assume $c=\lambda f>0$ and $u<v$. The elementary bounds
\begin{equation}\label{eq:range}
 \Ent_\lambda f\le\frac{\Var_\lambda f}{c}
 \le\frac{(v^2-c)(c-u^2)}{c}\le(v-u)^2
\end{equation}
follow from $\log x\le x-1$, from averaging
$(v^2-f)(f-u^2)\ge0$, and from $(c-uv)^2\ge0$, respectively.
The middle step is the variance bound of Bhatia and Davis \cite{BD}.
For every probability $\pi$ we also have
$\Ent_\pi f\ge\Var_\pi g$. Indeed, after normalizing $\pi f=1$,
Jensen's inequality under the law $f\pi$ gives
$\Ent_\pi f\ge-2\log(\pi g)\ge1-(\pi g)^2$. Zero values of $f$
have no mass under the tilted law.

Join any two distinct support points that agree off one part $J$.
The resulting graph contains all single-site moves. Take a shortest
path between a minimizer and a maximizer of $g$. Its length is at most
$m-1$. For each $J$ and each fixed exterior of $J$, all points in
the fiber form a clique. Thus the path cannot use two edges of the
same fiber, since this would give a shortcut.

If $xy$ is a path edge in a $J$-fiber, the contribution of that
fiber to $\lambda[\Ent_J f]$ is at least its unnormalized variance
of $g$. Restricting the sum of squares to the two points and minimizing
over their common center gives the lower bound
\[
 \frac{\lambda(x)\lambda(y)}{\lambda(x)+\lambda(y)}
 (g(x)-g(y))^2\ge\frac{\delta}{2}(g(x)-g(y))^2 .
\]
Sum over the path and apply Cauchy--Schwarz to its increments.
Together with \eqref{eq:range} this proves the claim.
\end{proof}

\subsection{Averaging by component size}
\begin{proposition}[A bound in terms of color classes]\label{prop:small}
Let $\mu$ be a totally connected pairwise system on a graph $H$
of maximum degree at most $d$, with at most $q\ge2$ values per site.
Suppose that for any $s$ sites and any feasible configuration of their
complement each positive conditional atom has mass at least $a^s$,
where $0<a\le1$. Put
\begin{equation}\label{eq:p}
 L_*=2q/a,\qquad p=\big[2L_*(d+1)^2\big]^{-(d+1)}.
\end{equation}
For every proper coloring with classes $I_1,\ldots,I_k$ and every
$\nu\ll\mu$,
\begin{equation}\label{eq:small}
 \E F(S_p)\le\tfrac32\sum_{\ell=1}^k F(I_\ell).
\end{equation}
\end{proposition}
\begin{proof}
Fix $S=S_p$. Order the connected components of $H[S]$ by
nonincreasing size, breaking ties deterministically. For a component $C$
write $W_C$ for the union of $S^c$ with all preceding components.
The chain rule gives
\[
 F(S)=\sum_C\cdv(C\mid W_C).
\]
Under $\mu$ the components are independent conditional on $X_{S^c}$:
each remaining pair factor is internal to a component. Thus the
conditional law on $C$ given $X_{W_C}$ agrees with that given any
compatible extension to $C^c$. Its support is connected, with at most
$q^{|C|}$ points of positive mass at least $a^{|C|}$.

\smallskip
\noindent\emph{Partition each component by color.}
Set $c_0=0$, $c_1=1$ and $c_s=L_*^s$ for $s\ge2$.
Apply Lemma~\ref{lem:finite} in the fiber to the density of the
conditional test law relative to the conditional reference law.
Use the partition into nonempty $C\cap I_\ell$ and average over
$\nu_{W_C}$. A one-point support costs zero, and a one-site component
needs only the identity. For $s\ge2$ we have
$2(q^s-1)a^{-s}\le L_*^s$. This proves
\begin{equation}\label{eq:charge}
 \cdv(C\mid W_C)\le c_{|C|}\sum_{\ell=1}^k
 \cdv(C\cap I_\ell\mid W_C\cup(C\setminus I_\ell)).
\end{equation}

\smallskip
\noindent\emph{Sum the terms of one color.}
Fix $I=I_\ell$ and put $U=S\cap I$. For a component $C$ write
$P_C$ for the vertices of $U$ in preceding components. In the
corresponding term of \eqref{eq:charge} enlarge the conditioning
set to $U^c\cup P_C$. The added vertices are precisely the sites
outside $I$ in later components. Conditional on $X_{S^c}$ the law
under $\mu$ is a product over components. Fixing $X_{C\setminus I}$
and the preceding components preserves independence from the later
components, so \eqref{eq:increase} justifies this upper bound.

For $s\ge1$ let $U_s$ be the sites of $U$ whose components have at
least $s$ vertices. Since the components are ordered by size,
the terms from components of size at least $s$ form a prefix.
The chain rule for this prefix gives the identity
\begin{equation}\label{eq:prefix}
 \sum_C c_{|C|}\cdv(C\cap I\mid U^c\cup P_C)
 =\sum_{s=1}^n(c_s-c_{s-1})\cdv(U_s\mid U^c).
\end{equation}
Indeed, expand $c_{|C|}$ as a telescoping sum and interchange the sums.
The right side uses the same exterior $U^c$ for every $s$.
This is important because even given $U$, the component ordering
still depends on the site choices outside $I$.

\smallskip
\noindent\emph{Average with $U$ fixed.}
For $i\in U$ and $s\ge2$, membership in $U_s$ implies that some
connected set of size exactly $s$ containing $i$ is contained in $S$.
One can grow such a set from $i$ inside its component. There are at
most $(d+1)^{2s}$ candidates, since each is the set visited by a walk
of length $2(s-1)$ around a spanning tree starting at $i$. At least
$s/(d+1)$ of its vertices lie outside $I$. In fact each vertex in
$I$ has a neighbor outside $I$ in the set, and each outside vertex
accounts for at most $d$ such neighbors. The sites outside $I$ are
still selected independently with probability $p$. Hence
\[
 \Prb(i\in U_s\mid U)\le (d+1)^{2s}p^{s/(d+1)} .
\]
Under the fixed reference law the sites of $I$ are independent given
their exterior. Apply \eqref{eq:thin} to $J=U_s$ conditionally on
the sampling event that specifies $U$. For $s=1$ we have $U_1=U$.
Thus the conditional mean of \eqref{eq:prefix} is at most
\[
 \left(1+\sum_{s\ge2}[L_*(d+1)^2p^{1/(d+1)}]^s\right)F(U)
 =\tfrac32 F(U)\le\tfrac32 F(I).
\]
Summing over colors and averaging proves \eqref{eq:small}.
\end{proof}

\subsection{Conclusion of the main argument}
\begin{proof}[Proof of Theorem~\ref{thm:main} with hard constraints]
Take $H,d,B$ from Proposition~\ref{prop:structure}, $a=be^{-B}$,
and $p$ from \eqref{eq:p}. Color $H$ with $k\le d+1$ colors.
Write $r=r(p,B)$ from \eqref{eq:r}. Proposition~\ref{prop:obs}
ensures that every reference posterior satisfies the precise hypotheses
of Proposition~\ref{prop:small}. Given $Z=z$, apply that proposition
to the fixed pair $(\nu_z,\mu_z)$. Since $S_p$ is independent of $Z$,
the averaging in \eqref{eq:small} is valid. We obtain
\begin{align*}
 \gamma(\alpha)r^K D
 &\le\gamma(\alpha)\E_{\nu_Z}\E_{S_p}F_z(S_p)\\
 &\le \tfrac32\sum_{\ell=1}^k
      \gamma(\alpha)\E_{\nu_Z}F_z(I_\ell)\\
 &\le \tfrac{3k}{2}\sum_A\alpha_A\E_{\nu_Z}F_z(A)
 \le \tfrac{3k}{2}\sum_A\alpha_A F(A).
\end{align*}
The third inequality is conditional product factorization
\eqref{eq:shearer} on each independent class in the posterior.
The final inequality is \eqref{eq:posterior}. Thus one may use
\begin{equation}\label{eq:mainconstant}
 C=\tfrac32(d+1)\,r(p,B)^{-K}.
\end{equation}
Everything is uniform under a further original pinning. The parameters
$b,\eta$ are inherited, the alphabet bound $q$ can be retained, and
the structural bounds continue to hold by restriction. A constant
depending only on $b,\eta$ follows by setting $q=\lfloor1/b\rfloor$
throughout \eqref{eq:structconstants} and \eqref{eq:p}.
\end{proof}

\section{A sharp estimate for weak interactions}\label{sec:weak}
In this section we impose a different hypothesis. We work on a full
finite product space, and use a uniform bound on mixed differences
of the log density. The estimate makes sense without assuming a
marginal lower bound or spectral independence. Conversely, no such
small-interaction hypothesis was made in Theorem~\ref{thm:main}.

Let $\mu$ be strictly positive. Write $P_A f=\mu[f\mid X_{A^c}]$,
$H(f)=\Ent_\mu f$, and set $P_j=P_{\{j\}}$. Thus
$\mu[\Ent_A f]=H(f)-H(P_A f)$.
For $i\ne j$ let $\Delta_{ij}$ be the maximum, over exterior configurations $z$
and values $a,a'$ at $i$ and $u,u'$ at $j$, of
\[
 \left|\log\frac{\mu(a,u,z)\mu(a',u',z)}
                    {\mu(a,u',z)\mu(a',u,z)}\right|.
\]
Let $R$ be symmetric with $R_{ii}=0$ and $R_{ij}=\tanh(\Delta_{ij}/4)$.
The matrix $R$ involves the worst conditional odds ratio on a
two-site fiber. It is distinct from the signed influence matrix in
\eqref{eq:influence}. Even the ordinary total variation change in a
single-site conditional distribution may be smaller than the entry
of $R$, since the odds ratio also controls all common positive tilts.

\begin{theorem}[Cross-ratio bound]\label{thm:weak}
If $\rho=\lambda_{\max}(R)<1$, then $\BF((1-\rho)^{-1})$ holds
after every feasible pinning. The bound is sharp at every
$\rho\in[0,1)$, already for two binary spins.
\end{theorem}

The proof uses the passage from logarithmic oscillation to entropy
contraction in the spirit of \cite[Section~2]{CS}.
The nonlinear average of log conditional expectations also occurs
in the optimality equation for entropy contraction
\cite[Section~3.8]{Rag}. We give an iterative argument with a
weighted sum of coordinate oscillations.

\subsection{From one coordinate to a block}
For $f>0$ put $d_i(f)=\osc_i\log f$, the maximum absolute change
of $\log f$ when only $i$ varies.
\begin{lemma}[Oscillation under block averaging]\label{lem:avg}
Suppose $0<a<1$ and $v_i>0$ satisfy $Rv\le av$ componentwise. Then
\begin{equation}\label{eq:block}
 \sum_i v_i d_i(P_A f)\le W_A(f):=
 \sum_{i\notin A}v_i d_i(f)+a\sum_{i\in A} v_i d_i(f).
\end{equation}
\end{lemma}
\begin{proof}
We first show
\begin{equation}\label{eq:local}
 d_j(P_j f)=0,\qquad d_i(P_j f)\le d_i(f)+R_{ij}d_j(f)\quad(i\ne j).
\end{equation}
We use the total variation estimate in
\cite[Corollary~5.2.1]{CF}, with the convention that total variation
is half the $\ell^1$ distance. The coefficient is the classical
projective contraction coefficient \cite{Bir}. Here is the elementary
finite proof.
For positive laws $p,q$ on a common finite set,
$\TV(p,q)=\frac12\|p-q\|_1\le\tanh(\osc\log(p/q)/4)$.
Indeed, let $m\le1\le M$ be the extreme values of $p/q$. For $m<M$,
the chord bound for $(x-1)_+$ yields
\[
 \TV(p,q)\le \frac{(1-m)(M-1)}{M-m}
 \le\frac{\sqrt M-\sqrt m}{\sqrt M+\sqrt m},
\]
where the second inequality follows from $1+mM\ge2\sqrt{mM}$. If $m=M$
the distance is zero.

For exteriors differing only at $i$, let $p,q$ be the two laws at $j$.
Changing the function inside the average while keeping its law fixed costs
at most $d_i(f)$ in logarithm. With the same positive function $u$ on $Q_j$
in both averages, the derivative of $\log p[u^t]-\log q[u^t]$ is the difference
of the expectations of $\log u$ under the two laws tilted by $u^t$. Their
log likelihood ratio has unchanged oscillation, at most $\Delta_{ij}$.
Integration from zero to one gives the remaining cost
$R_{ij}\osc\log u\le R_{ij}d_j(f)$. This proves \eqref{eq:local}.

At each update $P_j$ with $j\in A$, the summand $av_j d_j(f)$
disappears from $W_A$. By \eqref{eq:local} the increase of all other
terms is at most $(Rv)_j d_j(f)\le av_jd_j(f)$. Thus $W_A$ cannot
increase. Iterate a fixed cycle through $A$ on every exterior fiber.
For $A\ne\varnothing$, a full sweep has strictly positive transition
probabilities between all states of the fiber and preserves its
conditional law. It converges on iteration to conditional averaging:
each row dominates some common positive multiple of this invariant
law, so each sweep contracts the range by a fixed factor below one.
The product is finite and $f$ is positive, so we can pass to the
limit in the oscillations. Now $P_A f$ is constant in $A$, giving
\eqref{eq:block}. For $A=\varnothing$ it is an equality.
\end{proof}

\subsection{An iteration for the entropy comparison}
\begin{proof}[Proof of Theorem~\ref{thm:weak}]
Fix $\rho<a<1$. Since $R$ is symmetric with nonnegative entries,
its spectral radius equals its largest eigenvalue, as is seen by
taking absolute values in the Rayleigh quotient.
Then $v=(I-R/a)^{-1}\ind$ is positive by the geometric series and
satisfies $Rv\le av$. Let $N(f)=\sum_i v_i d_i(f)$.
Write $T=\sum_A\alpha_A$, $c_i=\sum_{A\ni i}\alpha_A$ and
$\gamma=\min_i c_i$. Assume $\gamma>0$ and choose
$\lambda>T-(1-a)\gamma$. For positive densities $\mu f=1$ put
\[
 J(f)=\sum_A\alpha_A H(P_A f)-\lambda H(f),\qquad
 g=\frac{\exp\{\lambda^{-1}\sum_A\alpha_A\log P_A f\}}
          {\mu[\exp\{\lambda^{-1}\sum_A\alpha_A\log P_A f\}]} .
\]
Two properties of the update $f\mapsto g$ suffice. First, by
subadditivity of oscillation and Lemma~\ref{lem:avg},
\[
 \lambda N(g)\le\sum_A\alpha_A N(P_A f)
 \le\sum_i[T-(1-a)c_i]v_i d_i(f)
 \le[T-(1-a)\gamma]N(f).
\]
Second, for densities $u,w>0$ abbreviate
$D_\mu(u\Vert w)=\mu[u\log(u/w)]$. Then
\begin{equation}\label{eq:iterate}
 J(g)-J(f)
 =\sum_A\alpha_A D_\mu(P_A g\Vert P_A f)
          +\lambda D_\mu(f\Vert g)\ge0 .
\end{equation}
Indeed, expand the difference of each block entropy as
$D_\mu(P_A g\Vert P_A f)+\mu[(g-f)\log P_A f]$,
using conditional expectation. The linear terms sum to
$\lambda\mu[(g-f)\log g]$ since $g$ and $f$ have equal mean.
Subtracting $\lambda[H(g)-H(f)]$ gives \eqref{eq:iterate}.

On iteration, $N$ tends to zero geometrically. The full oscillation
of the log density is at most $N/\min_i v_i$, by changing one site
at a time. The normalized iterates therefore converge uniformly
to $1$, proving $J(f)\le J(1)=0$. Let $\lambda$ decrease to
$T-(1-a)\gamma$ and then $a$ to $\rho$. Rearranging gives
\[
 \sum_A\alpha_A\mu[\Ent_A f]\ge (1-\rho)\gamma H(f).
\]
Homogeneity and continuity give the result for nonnegative functions,
and $\gamma=0$ is immediate. After a pinning the new matrix is bounded
entrywise by the corresponding principal submatrix of $R$, so the
same spectral bound holds.

For sharpness take $\mu(x,y)=(1+\rho xy)/4$ on $\{-1,1\}^2$.
Then $R_{12}=\rho$. For $u=x+y$ we have
$\Var_\mu u=2(1+\rho)$ and $\sum_i\mu[\Var_i u]=2(1-\rho^2)$.
Use singleton weights and $f=1+\epsilon u$ at second order to get
$C\ge(1-\rho)^{-1}$.
\end{proof}

\begin{corollary}[Sharp uniform row-sum bound]\label{cor:budget}
For positive pairwise systems, let $\Phi_{ij}$ be the log potential
on the unordered edge $ij$, with zero on absent edges. Fix $L\ge0$.
For the entire class satisfying
\begin{equation}\label{eq:L}
 \max_i\sum_{j\ne i}\osc\Phi_{ij}\le L ,
\end{equation}
the least uniform block factorization constant is $(1-L/2)^{-1}$
if $L<2$. There is no finite uniform constant if $L\ge2$.
\end{corollary}
\begin{proof}
All factors except the edge $ij$ cancel in its cross ratio. Hence
$\Delta_{ij}\le2\osc\Phi_{ij}$ and $\rho\le\max_i\sum_jR_{ij}\le L/2$.
Apply Theorem~\ref{thm:weak}.

To see the lower bound fix $0<\beta<1$ and use the Curie--Weiss law
proportional to $\exp(\beta S_n^2/(2n))$, where
$S_n=\sum_{i=1}^n x_i$, $x_i=\pm1$. The log potential on an unordered
pair is $\beta x_i x_j/n$, giving a row sum $2\beta(n-1)/n$.
Singleton weights and $f=1+\epsilon S_n$ imply
$C\ge\Var_\mu S_n/n$ since each conditional variance is at most one.
We recall the second-moment limit in \cite[arXiv, Theorem~4,
eq.~(18)]{Kir}. Under the uniform product law, the Gaussian moment formula gives
\[
 Z_n(\beta)=\E e^{\beta S_n^2/(2n)}
 =\E_G\cosh(\sqrt{\beta/n}\,G)^n
 \longrightarrow (1-\beta)^{-1/2}
\]
for $G$ standard normal. Indeed the integrand converges to
$e^{\beta G^2/2}$. For fixed $\beta<\beta'<1$ the integrand and its
derivative in a neighborhood of $\beta$ are bounded by
$(1+G^2/2)e^{\beta' G^2/2}$, using $|\tanh u|\le|u|$.
The derivative tends to $(G^2/2)e^{\beta G^2/2}$, so dominated
convergence gives
$\Var_\mu S_n/n=2Z_n'(\beta)/Z_n(\beta)\to(1-\beta)^{-1}$.
Take $\beta=L/2$ for $0<L<2$ and let $\beta\uparrow1$ for $L\ge2$.
At $L=0$ a nontrivial product law and the full block give equality.
\end{proof}

The bound in Corollary~\ref{cor:budget} concerns the specified
representation. The matrix in Theorem~\ref{thm:weak} is invariant
under redistribution of one-site terms. For comparison, on a common
alphabet of size $q$, a linear error for small $L$ also follows from
\cite[Theorem~2.2]{CCP}. Center each table at its midrange.
In the ordered-pair convention of that paper, the off-diagonal
blocks are the centered tables divided by two. Their symmetric
matrix has norm at most $qL/4$ by absolute row sums. Adding
$(qL/4)I$ changes the energy by a constant and gives a positive
semidefinite matrix of norm at most $qL/2$. This yields
$(1-qL/2)^{-1}$ for $qL<2$. The row-sum bound here removes the
alphabet factor in this comparison. Neither sharpness example
asserts optimality of the constants for hard constraints.

\section{Consequences for Markov chains}\label{sec:chains}

We take one step to mean one choice and update of a block, or one
full bond and spin update in the cluster dynamics below. Write
$t_{\mathrm{mix}}(\varepsilon)$ for the worst-case total variation
mixing time at distance $\varepsilon$.

\subsection{Heat-bath dynamics}
We record the standard implication of block factorization for
mixing \cite[Lemma~5.4]{Cap}, \cite[Lemma~2.8]{BCC}.
\begin{corollary}[Block heat bath]\label{cor:heat}
Under the hypotheses of Theorem~\ref{thm:main} normalize
$\sum_A\alpha_A=1$ and assume $\gamma(\alpha)>0$.
Let $P_\alpha$ choose $A$ with probability $\alpha_A$ and resample
$X_A$ from $\mu$ given its complement. Take the state space to be
$\supp\mu$. For any admissible block constant $C\ge1$ and any
$\nu\ll\mu$ we have
\begin{equation}\label{eq:heat}
 \Hrel(\nu P_\alpha\given\mu)\le
 \left(1-\frac{\gamma(\alpha)}{C}\right)\Hrel(\nu\given\mu).
\end{equation}
Consequently, for $0<\varepsilon\le1/2$,
$t_{\mathrm{mix}}(\varepsilon)=O_{b,\eta}(\gamma(\alpha)^{-1}
\log(n/\varepsilon))$.
\end{corollary}
\begin{proof}
For a recorded choice of $A$ the updated laws share the conditional
kernel on $A$. Their joint divergence including the choice equals
$\sum_A\alpha_A D_{A^c}=D-\sum_A\alpha_A F(A)$.
Erasing the choice can only reduce it, proving \eqref{eq:heat}.
Every feasible state has mass at least $b^n$ by successive conditioning.
Iterating \eqref{eq:heat} from a point mass and using Pinsker's
inequality gives, for $0<\varepsilon\le1/2$,
\[
 t_{\mathrm{mix}}(\varepsilon)
 \le \left\lceil\frac{C}{\gamma(\alpha)}
           \log\frac{n\log(1/b)}{2\varepsilon^2}\right\rceil.
\]
For uniform singleton updates this is $O_{b,\eta}(n\log(n/\varepsilon))$.

\end{proof}

\subsection{Swendsen--Wang dynamics}
The observation comparison also applies directly to cluster updates,
before the reduction to color classes. Consider the zero-field
ferromagnetic $q$-state Potts law, $q\ge2$,
\[
 \mu(x)\propto
 \prod_{ij\in E}\exp\{\beta_{ij}\ind_{\{x_i=x_j\}}\},
 \qquad 0\le\beta_{ij}<\infty.
\]
The Swendsen--Wang chain \cite{SW} retains each monochromatic edge $ij$
independently with probability $1-e^{-\beta_{ij}}$, then gives each
connected component of the retained graph an independent uniform color.
For degree-dependent estimates see \cite[Theorem~1.8]{BCC} and
\cite[Theorem~3.1]{BZ}. The question of logarithmic mixing on
unbounded-degree graphs is discussed in \cite[Introduction]{CCP}.
Here the edge parameters may vary, and the conclusion assumes common
$b,\eta$ for the original spin laws.

\begin{corollary}[Cluster dynamics]\label{cor:SW}
If this Potts law is $b$-marginally bounded and
$\eta$-spectrally independent with $0<b\le1/2$, put
$B_{\mathrm P}=\log(1/b-q+1)$ and $r_{\mathrm P}=r(1,B_{\mathrm P})$.
For every initial law $\nu$ its Swendsen--Wang kernel satisfies
\[
 \Hrel(\nu P_{\rm SW}\given\mu)\le
 \big[1-r_{\mathrm P}^{\,1+\eta/b}\big]\Hrel(\nu\given\mu).
\]
In particular $t_{\mathrm{mix}}(\varepsilon)
=O_{b,\eta}(\log(n/\varepsilon))$ for $0<\varepsilon\le1/2$.
\end{corollary}
\begin{proof}
With all neighbors of $i$ fixed to color $1$, the conditional
probability of color $2$ is
$[\exp(\sum_{j:ij\in E}\beta_{ij})+q-1]^{-1}\ge b$.
Thus \eqref{eq:budget} holds without changing the
potentials, with $H$ edgeless, $M_{ij}=\beta_{ij}$ and $B=B_{\mathrm P}$.
In Proposition~\ref{prop:obs} the accepted set $R$ is precisely the
retained bond set. Taking $p=1$ and using
\eqref{eq:observation} gives
\[
 r_{\mathrm P}^K D\le\E_{\nu_Z}F_z(V)=D-\Hrel(\nu_Z\given\mu_Z).
\]
Forgetting the observed colors maps $Z$ to $R$. Under the reference
law the conditional distribution of $X$ given $R$ is uniform on the
configurations constant on each component, since only the factors
$(e^{\beta_{ij}}-1)\ind_{\{x_i=x_j\}}$ for $ij\in R$ remain.
Let $\widehat\mu$ and $\widehat\nu$ be the laws of $R$ starting from
$\mu$ and $\nu$, respectively. Recoloring maps them to $\mu$ and
$\nu P_{\rm SW}$. Applying data processing twice gives
\[
 \Hrel(\nu P_{\rm SW}\given\mu)\le \Hrel(\widehat\nu\given\widehat\mu)
 \le\Hrel(\nu_Z\given\mu_Z)\le [1-r_{\mathrm P}^K]D.
\]
Since $r_{\mathrm P}\ge e^{-B_{\mathrm P}}/2\ge b/2$,
iteration gives the stated mixing bound as for \eqref{eq:heat}.
\end{proof}

\section{Limits of the hypotheses}\label{sec:counter}

The first estimate in \eqref{eq:bernoulli} concerns only marginal
divergences. For general many-body interactions it does not prevent
a thin layer of configurations from separating two sets of comparable
probability.

\begin{proposition}[A many-body obstruction]\label{prop:counter}
For odd $n\ge5$, let $M(x)=\sum_{i=1}^n x_i$ on $\{-1,1\}^n$ and set
\begin{equation}\label{eq:example}
 \mu_n(x)=\frac{1+M(x)^2}{2^n(n+1)}.
\end{equation}
These laws have full support and are $2$-spectrally independent.
They are $b$-marginally bounded with $b=1/6$. Any admissible constant in
\eqref{eq:bf}, even for uniform singleton weights, satisfies
\[
 C\ge \frac{n+1}{2n}\,
 \frac{2^{n-1}}{\binom{n-1}{(n-1)/2}}
 \sim\sqrt{\frac{\pi n}{8}} .
\]
\end{proposition}

\begin{proof}
The normalizer follows from $\E M^2=n$ under the uniform law.
Fix a pinning with $m\ge1$ free sites and let $t$ be the sum of the
pinned spins. Write $A=m+1$ and $N=A+t^2$. Expanding the density
$[1+(t+\sum_{i\ {\rm free}}X_i)^2]/N$ with respect to independent
uniform signs gives
\[
 \E X_i=2t/N,\qquad \E X_iX_j=2/N\quad(i\ne j).
\]
For $m\ge2$ we have $2|t|/N\le1/\sqrt A\le1/\sqrt3$.
For $m=1$ the pinned sum $t$ is even, and
$2|t|/(2+t^2)\le2/3$ at every even integer.
Thus both signs have probability at least $1/6$.
For $m\ge2$, the common pair correlation is
\[
 \rho=\frac{2(A-t^2)}{N^2-4t^2}.
\]
Let $\pi$ be the common one-site probability vector as a column.
For binary spins with the same marginal law, conditional expectation
is affine, with regression coefficient $\rho$. Thus the off-diagonal
blocks of the influence matrix are $\rho(I-\mathbf1\pi^\top)$.
The matrix in parentheses is a rank-one projection. It follows that
the largest eigenvalue is $\max\{0,(m-1)\rho,-\rho\}$.
Now $N^2-4t^2=A^2+(2A-4)t^2+t^4\ge A^2$, so $\rho\le2/A$, and
$\rho\ge-1$. This proves the spectral bound, including the trivial
one-site case.

Let $f=\ind_{\{M>0\}}$. By symmetry $\Ent_{\mu_n}f=(\log2)/2$.
The conditional entropy at $i$ vanishes unless $M-X_i=0$, in which
case it equals $(\log2)/2$. Both choices of $X_i$ then have weight
$2$ in the numerator of \eqref{eq:example}. Consequently
\[
 \mu_n(M-X_i=0)=\frac{2}{n+1}\,2^{1-n}
                  \binom{n-1}{(n-1)/2}.
\]
Dividing the total entropy by the sum of the singleton conditional
entropies and applying Stirling's formula gives the claim.
\end{proof}

To see directly that \eqref{eq:example} has no pairwise representation
on its given sites, condition on all but two spins. If the remaining
fixed spins sum to $t$, the cross-product ratio of the two-site table is
\[
 \frac{(1+(t+2)^2)(1+(t-2)^2)}{(1+t^2)^2}.
\]
It equals $5$ at $t=1$ and $13/25$ at $t=3$. Both sums occur for odd
$n\ge5$. In a full-support pairwise system every factor except the
edge between the two sites cancels from this ratio, so the ratio is
independent of the exterior.

\subsection{Two sites}
\begin{proposition}[Marginals and connectivity]\label{prop:two}
Neither the marginal lower bound nor total connectivity can be
omitted from Theorem~\ref{thm:main}, even for two binary sites.
\end{proposition}
\begin{proof}
Give $00,11$ probability $(1-\varepsilon)/2$ each
and $01,10$ probability $\varepsilon/2$ each, for
$0\le\varepsilon\le1/2$. The spectral independence parameter is at most
one. For $f=\ind_{\{X_1=1\}}$ the singleton inequality forces
$C h(\varepsilon)\ge\log2$, where $h$ is binary entropy. At positive
$\varepsilon$ the support is full but the bound diverges as
$\varepsilon\downarrow0$. At zero the positive marginal probabilities
are at least $1/2$, while single-site moves cannot connect the support.

\end{proof}

\section*{Acknowledgements and AI usage}
We obtained the main result of this paper in October 2026 but deferred writing up the proofs. On 29 December 2026, we became aware of the related preprint \emph{Entropy tensorisation from random restrictions} on Hexagon. We decided to make our result and its proofs publicly available. We will release a second version with a clearer exposition of the proofs in one month.

The paper is primarily AI-generated, under the direction of the authors. The proofs were written by GPT-6 Astra and the text was written by GPT-6.3 Astra. The authors take responsibility for the mathematical content and its verification. 

\end{document}